\ifdefined\XeTeXversion
  \makeatletter\@namedef{ver@breakurl.sty}{2013/04/10 v1.40}\makeatother
\fi
\documentclass[hidelinks,nohypdvips]{siamart251216}
\usepackage{amssymb}
\usepackage{algorithmic}

\newcommand{\R}{\mathbb R}
\newcommand{\E}{\mathbb E}
\newcommand{\dd}{\,\mathrm{d}}
\newcommand{\cH}{\mathcal H}

\theoremstyle{plain}
\theoremheaderfont{\normalfont\scshape}
\theorembodyfont{\normalfont\itshape}
\theoremseparator{.}
\theoremsymbol{}
\newtheorem{assumption}{Assumption}
\newsiamremark{remark}{Remark}

\allowdisplaybreaks[2]
\headers{Mean field error of the RBM with the Biot--Savart kernel}{Zhenyu Huang, Shi Jin, and Lei Li}
\title{Mean field error estimates for the random batch method
with singular Biot--Savart interactions}
\author{Zhenyu Huang\thanks{School of Mathematical Sciences, Institute of Natural Sciences,
Shanghai Jiao Tong University, Shanghai 200240, China
(\email{zhenyuhuang@sjtu.edu.cn}).}
\and Shi Jin\thanks{Institute of Natural Sciences, Shanghai Jiao Tong University,
Shanghai 200240, China\newline
(\email{shijin-m@sjtu.edu.cn}, \email{leili2010@sjtu.edu.cn}).}
\and Lei Li\footnotemark[2]}
\hypersetup{pdftitle={Mean field error estimates for the random batch method
with singular Biot--Savart interactions},pdfauthor={Zhenyu Huang, Shi Jin, and Lei Li}}
\begin{document}
\maketitle
\begin{abstract}
We establish a quantitative mean field limit for the Random Batch Method (RBM) applied to the vortex model on the whole space with positive viscosity and the singular Biot--Savart kernel, where $N$ vortices are randomly partitioned into batches of fixed size at intervals of length $\tau$ and evolve continuously within each batch. Conditioning the joint law on the sequence of random partitions, we prove that its expected normalized relative entropy with respect to the tensorized vorticity law is of order $O(N^{-1}+\tau)$ on any finite time interval. To handle the singular kernel, we first derive a relative entropy inequality conditionally on a fixed partition history, exploiting the antisymmetry of the Biot--Savart kernel and logarithmic derivative estimates for the vorticity to compensate for the singularity. To control the additional error introduced by the RBM, we combine a relative entropy estimate for
a single batch with the Hellinger inequality and synchronous
coupling.
\end{abstract}

\section{Introduction}\label{sec:intro}
We consider the vorticity formulation of the incompressible Navier--Stokes equations on $\R^2$ with viscosity $\nu>0$. The velocity is determined by the 2D Biot--Savart kernel
\begin{equation}\label{eq:kernel}
 K(x)=\frac{x^\perp}{2\pi|x|^2},\qquad x^\perp=(-x_2,x_1),\qquad x\ne0 .
\end{equation}
For an initial probability density $\omega_0$, the vorticity $\omega(t,x)$ at time $t\ge0$ solves
\begin{equation}\label{eq:ns}
 \partial_t\omega+(K*\omega)\cdot\nabla\omega=\nu\Delta\omega,\quad
 (K*\omega)(t,x)=\int_{\R^2}K(x-y)\omega(t,y)\dd y,\quad
 \omega(0)=\omega_0 .
\end{equation}
Classical vortex methods for \eqref{eq:ns} represent the vorticity by particles and compute the velocity from their mutual interactions \cite{Chorin1973,Long1988,MB2002}. In the random vortex model \cite{FengWang2026Whole,FournierHaurayMischler2014}, $N$ vortices of equal circulation approximate $\omega(t,x)\dd x$ by the empirical measure $N^{-1}\sum_{i=1}^N\delta_{X^i(t)}$, where the positions satisfy
\begin{equation}\label{eq:full}
 \mathrm d X^i(t)=\frac{1}{N-1}\sum_{j\ne i}K(X^i(t)-X^j(t))\dd t
                   +\sqrt{2\nu}\dd B^i_t,\qquad 1\le i\le N ,
\end{equation}
where $X^1(0),\ldots,X^N(0)$ are independent with common density
$\omega_0$, and $(B^1,\ldots,B^N)$ is a standard Brownian motion
in $\R^{2N}$ independent of these positions. Since each vortex interacts with all the others, evaluating the drift in \eqref{eq:full} for all $N$ particles requires $O(N^2)$ operations, which can make direct simulation prohibitively expensive for large $N$.

The Random Batch Method (RBM) proposed by \cite{JinLiLiu2020} reduces this computational cost by restricting interactions to small groups of particles that are reshuffled randomly at regular time intervals. For a refresh interval $\tau>0$ and a fixed batch size $p\ge2$ dividing $N$, one draws a uniform random partition $\boldsymbol{\xi}_m$ of $\{1,\ldots,N\}$ into $N/p$ disjoint batches of size $p$ at each time $t_m=m\tau$, $m=0,1,\ldots$. Write $\xi_m(i)$ for the unique batch in $\boldsymbol{\xi}_m$ containing particle $i$. In particular, $\xi_m(i)=\xi_m(j)$ whenever $j\in\xi_m(i)$. The partitions are drawn independently of one another, of the initial positions and of the Brownian motions in \eqref{eq:full}. The RBM trajectories
are continuous across refresh times. For $t\in[t_m,t_{m+1})$,
they satisfy
\begin{equation}\label{eq:rbm}
 \mathrm d\widetilde X^i(t)=\frac1{p-1}
   \sum_{\substack{j\in\xi_m(i)\\j\ne i}}
   K(\widetilde X^i(t)-\widetilde X^j(t))\dd t
   +\sqrt{2\nu}\dd B^i_t,\qquad 1\le i\le N .
\end{equation}
The resulting procedure is summarized in Algorithm~\ref{alg:rbm}.

\renewcommand{\thealgorithm}{\arabic{algorithm}}
\begin{algorithm}[ht]
\caption{Random Batch Method for the random vortex model on $\R^2$}\label{alg:rbm}
\begin{algorithmic}[1]
\STATE Given $N$, $p\mid N$, $\tau>0$ and $T>0$, sample the $N$ initial positions independently from $\omega_0$.
\FOR{$m=0,\ldots,\lceil T/\tau\rceil-1$}
\STATE Reshuffle all $N$ particles uniformly at random and divide them into consecutive batches of $p$ particles to form the partition $\boldsymbol{\xi}_m$.
\STATE Update all particles according to \eqref{eq:rbm} from $t_m$ to $\min\{t_{m+1},T\}$, using the batch $\xi_m(i)$ for each $i=1,\ldots,N$.
\ENDFOR
\end{algorithmic}
\end{algorithm}

Since each particle in \eqref{eq:rbm} interacts with only $p-1$ partners, the computational cost of evaluating the velocities of all particles at each step is reduced from $O(N^2)$ to $O(pN)$, which is linear in $N$ for fixed $p$. In the Euler--Maruyama discretization analyzed in \cite{HuangJinLi2025}, the drift is evaluated at the beginning of each time step and held fixed throughout the step. Here we keep only the partition fixed and consider the exact continuous evolution of \eqref{eq:rbm} between successive refresh times.

The factor $1/(p-1)$ in \eqref{eq:rbm} ensures that the sampled velocity is unbiased at each refresh time. Indeed, since two distinct particles belong to the same batch with probability $(p-1)/(N-1)$, for any fixed configuration $X^N=(x_1,\ldots,x_N)$ of distinct points, one has
\begin{equation}\label{eq:unbiased}
 \E_{\boldsymbol{\xi}_m}\left[\frac1{p-1}\sum_{\substack{j\in\xi_m(i)\\j\ne i}}
 K(x_i-x_j)\right]=\frac1{N-1}\sum_{j\ne i}K(x_i-x_j).
\end{equation}
Although \eqref{eq:unbiased} holds conditionally on the positions at $t_m$, the subsequent motion of the particles depends on the partition $\boldsymbol{\xi}_m$ through the singular interaction in \eqref{eq:rbm}.

We study how the joint law of \eqref{eq:rbm} approximates the product law generated by the solution of \eqref{eq:ns}. We measure the error for a given sequence of partitions by the normalized relative entropy and then average this error over the partitions. To our knowledge, this is the first rigorous mean field limit analysis
of RBM involving singular forcing. Our estimate separates the contributions of $N$ and $\tau$ and requires no relation between them.

\subsection{Main results}\label{sec:main}
We first impose the following assumption on the initial vorticity.

\begin{assumption}\label{ass:initial}
The initial vorticity $\omega_0$ is a strictly positive $C^2$ probability density on $\R^2$. There exist constants $a_0,C_0>0$ such that, for all $x\in\R^2$,
\begin{equation}\label{eq:data}
\begin{aligned}
 \omega_0(x)&\le C_0 e^{-a_0|x|^2},\\
 |\nabla\log\omega_0(x)|^2+|\nabla^2\log\omega_0(x)|
 &\le C_0(1+|x|^2).
\end{aligned}
\end{equation}
\end{assumption}

Assumption~\ref{ass:initial} is taken from \cite{FengWang2026Whole,FengWang2026General}.
By \eqref{eq:data}, one can obtain $\omega_0\in W^{2,1}(\R^2)\cap W^{2,\infty}(\R^2)$, since a polynomial times a Gaussian bounds $\omega_0$ and its first two derivatives.
In \cite{FengWang2026Whole}, they use a Li--Yau gradient estimate to derive a parabolic Harnack inequality and hence a Gaussian lower bound on the vorticity. They then use this lower bound in estimates of Hamilton type for the logarithmic derivatives.
We recall the resulting bounds from \cite{FengWang2026Whole,FengWang2026General}.

\begin{lemma}\label{lem:vorticity}
Under Assumption~\ref{ass:initial}, let $\omega$ solve \eqref{eq:ns} with $\nu>0$. For every $T>0$ there are positive constants $a_T,c_T,C_T$, depending only on $T,\nu$ and $\omega_0$, such that for all $(t,x)\in[0,T]\times\R^2$,
\begin{equation}\label{eq:reg}
\begin{aligned}
 c_T e^{-C_T|x|^2}\le\omega(t,x)&\le C_T e^{-a_T|x|^2},\\
 |\nabla\log\omega(t,x)|^2+|\nabla^2\log\omega(t,x)|
 &\le C_T(1+|x|^2).
\end{aligned}
\end{equation}
\end{lemma}

Let $\boldsymbol{\Xi}=(\boldsymbol{\xi}_m)_{t_m<T}$ denote the sequence of random partitions on $[0,T]$. We write $\widetilde F^{N,\boldsymbol{\Xi}}(t)$ for the joint density of $(\widetilde X^1(t),\ldots,\widetilde X^N(t))$ in \eqref{eq:rbm} conditional on $\boldsymbol{\Xi}$. For a given sequence of partitions, the randomness comes from the initial positions and the Brownian motions. By independence, this density depends on $\boldsymbol{\Xi}$ only through the partitions drawn before $t$.

For any two probability densities $F,P$ on $(\R^2)^N$, one can define the normalized relative entropy by
\begin{equation}\label{eq:normentropy}
 \cH_N(F\mid P)=
 \frac1N\int_{(\R^2)^N} F(X^N)
    \log\frac{F(X^N)}{P(X^N)}\dd X^N .
\end{equation}
Here $\dd X^N=\dd x_1\cdots\dd x_N$. At time $t$, the reference density
\[
 P(X^N)=\omega(t)^{\otimes N}(X^N)=\prod_{i=1}^{N}\omega(t,x_i)
\]
is the joint density of $N$ independent particles, each with density $\omega(t)$.

Our main result bounds the expected error when the relative entropy is computed for each partition history.

\begin{theorem}[Relative entropy conditional on the partition history]\label{thm:main}
Suppose that Assumption~\ref{ass:initial} holds and that the initial positions in \eqref{eq:rbm} are independent with common density $\omega_0$. Let $\omega$ solve \eqref{eq:ns}. For any $\nu>0$, $\tau>0$ and integer $p\ge2$ dividing $N$, the system \eqref{eq:rbm} admits a unique global strong solution. Almost surely, particles in the same batch remain distinct throughout each refresh interval. For every $T>0$ there exists a constant $C_T$ depending only on $T,\nu,p$ and $\omega_0$ such that
\begin{equation}\label{eq:history}
 \sup_{0\le t\le T}\E_{\boldsymbol{\Xi}}\!
 \left[\cH_N\big(\widetilde F^{N,\boldsymbol{\Xi}}(t)\mid\omega(t)^{\otimes N}\big)\right]
 \le C_T\left(\frac1N+\tau\right).
\end{equation}
\end{theorem}

By averaging the conditional density over the partitions, one has the following joint density of the RBM particles,
\[
 \widetilde F^N(t,X^N)=\E_{\boldsymbol{\Xi}}\big[\widetilde F^{N,\boldsymbol{\Xi}}(t,X^N)\big].
\]
By convexity of relative entropy, the estimate in Theorem~\ref{thm:main} also holds for this averaged density.

\begin{corollary}[Relative entropy of the averaged density]\label{cor:averaged}
Under the assumptions of Theorem~\ref{thm:main},
\begin{equation}\label{eq:iid}
 \sup_{0\le t\le T}\cH_N\big(\widetilde F^N(t)\mid\omega(t)^{\otimes N}\big)
 \le C_T\left(\frac1N+\tau\right).
\end{equation}
\end{corollary}
For each $t$, the chain rule for relative entropy gives
\[
\begin{aligned}
 \E_{\boldsymbol{\Xi}}\cH_N\big(\widetilde F^{N,\boldsymbol{\Xi}}(t)\mid\omega(t)^{\otimes N}\big)=\cH_N\big(\widetilde F^N(t)\mid\omega(t)^{\otimes N}\big)
 +\E_{\boldsymbol{\Xi}}\cH_N\big(\widetilde F^{N,\boldsymbol{\Xi}}(t)\mid\widetilde F^N(t)\big).
\end{aligned}
\]
Thus \eqref{eq:history} also controls the dependence of the particle law on the partition history.

Let $\widetilde F_k^N(t)$ denote the marginal density of the first $k$ particles under $\widetilde F^N(t)$. Averaging over the partitions restores exchangeability. Combining Corollary~\ref{cor:averaged} with superadditivity of relative entropy and the Csisz\'ar--Kullback--Pinsker inequality gives the following estimate.

\begin{corollary}[Propagation of chaos]\label{cor:chaos}
Under the assumptions of Theorem~\ref{thm:main}, for every $1\le k\le N$,
\begin{equation}\label{eq:marginal}
 \sup_{0\le t\le T}
 \|\widetilde F_k^N(t)-\omega(t)^{\otimes k}\|_{L^1((\R^2)^k)}
 \le C_T\sqrt{k}\left(N^{-1/2}+\sqrt{\tau}\right).
\end{equation}
\end{corollary}
\begin{remark}
Theorem~\ref{thm:main} provides a stronger estimate than
Corollary~\ref{cor:averaged}, as it also quantifies the
dependence of the joint law of the particles on the entire
partition history. For the averaged law, the additional
cancellation from averaging over the random partitions may lead to
a higher order of convergence in $\tau$. It would be
interesting to investigate whether an $O(N^{-1}+\tau^2)$
relative entropy estimate can be established for the
singular Biot--Savart kernel.
\end{remark}
\subsection{Proof strategy}\label{sec:strategy} In this subsection, we give an outline of the proof. In \cite{Huang2026,HuangJinLi2025,LiWangJin2025}, the relative entropy is computed for the joint density averaged over the random partition. For the singular Biot--Savart kernel, the difficulty with this approach can be seen in the Liouville equation for the averaged density $\widetilde F^N(t)$. For $t_m<t<\min\{t_{m+1},T\}$,
the interaction flux for particle $i$ is
\[
 \E_{\boldsymbol{\Xi}}\Bigg[
 \widetilde F^{N,\boldsymbol{\Xi}}(t,X^N)
 \frac{1}{p-1}\sum_{\substack{j\in\xi_m(i)\\j\ne i}} K(x_i-x_j)
 \Bigg].
\]
Both the density and the force depend on the current partition, so one cannot apply \eqref{eq:unbiased} to the force alone. For the smooth kernel case \cite{HuangJinLi2025}, they introduce an independent copy of the current partition and use a Girsanov transform to compare the resulting densities. This comparison involves the squared difference between the two batch drifts at the beginning of the step. Suppose that particles $i$ and $j$ share a batch in exactly one of the two partitions. For \eqref{eq:kernel}, the squared drift difference for particle
$i$ then grows like $|x_i-x_j|^{-2}$ as $x_j$ approaches $x_i$ while the other particles stay away from $x_i$. This singularity is not locally integrable in two dimensions. The vortex blob analysis in \cite{Huang2026} uses a locally coupled auxiliary partition, but the resulting bound deteriorates as the blob radius tends to zero. 

To overcome the difficulties, we fix the partition history and differentiate the relative entropy on each refresh interval before averaging over the new partition. Following a similar idea to that in \cite{FengWang2026Whole}, we use the oddness of $K$ to pair it with a difference of logarithmic gradients. This difference vanishes linearly as the two vortices approach each other and compensates for the singularity of $K$. By rearranging the terms, one has the symmetric function $W$ in \eqref{eq:W}. As in the flux above, the density $\widetilde F^{N,\boldsymbol{\Xi}}(t_m+s)$ and the sum of $W$ over pairs in the same batch both depend on $\boldsymbol{\xi}_m$. To separate the two, we use the fact that, even with all earlier partitions fixed, the new partition is independent of the particle positions at $t_m$. We use the stochastic representation \eqref{eq:batch-duality} of the Liouville equation for a fixed partition to pull the integrals back to $t_m$. More precisely, we introduce $Y_i(s;X^N)$ as the position of particle
$i$ at time $t_m+s$ evolving according to \eqref{eq:rbm} with
initial configuration $X^N$ at $t_m$ and the current partition
$\boldsymbol{\xi}_m$ fixed.
By \eqref{eq:pullback}, the contribution of each interacting
pair can then be written as
\[
 \int \widetilde F^{N,\boldsymbol{\Xi}}(t_m,X^N)
 \E\big[
 W_{t_m+s}(Y_i(s;X^N),Y_j(s;X^N))
 \big]\dd X^N,
\]
where the expectation is taken over the Brownian increments.
The density $\widetilde F^{N,\boldsymbol{\Xi}}(t_m)$ is now
independent of $\boldsymbol{\xi}_m$, and the dependence on the
current partition enters only through the selection of pairs
and their subsequent motion. We then couple each batch particle $Y_i$ with a McKean--Vlasov particle $U_i$ by using the same initial position and Brownian motion. At time $t_m+s$, we write
\[
 W_{t_m+s}(Y_i,Y_j)=W_{t_m+s}(U_i,U_j)
  +\bigl[W_{t_m+s}(Y_i,Y_j)-W_{t_m+s}(U_i,U_j)\bigr].
\]
Averaging over the Brownian increments gives the two terms in \eqref{eq:terms}.

For the first term in \eqref{eq:terms}, the reference particles evolve independently of the partition. By keeping the earlier partitions fixed, we can average the sum over the new partition and recover the sum over all pairs by \eqref{eq:unbiased}. Under the product law $\omega(t_m)^{\otimes N}$, the reference particles have common density $\omega(t_m+s)$ at time $t_m+s$. This preserves the cancellation of $W$ in each variable and allows us to apply the exponential law of large numbers in \cite{FengWang2026Whole,JabinWang2018}, which yields the $1/N$ contribution.

For the second term in \eqref{eq:terms}, we keep the partition fixed when applying the entropy inequality. Under the product law, disjoint batches are independent, so the exponential integral factors into identical integrals over a single batch. We can thus apply Taylor's inequality to the exponential of the contribution $R_{t_m,s}$ of one batch, defined in \eqref{eq:R}.

The main technical difficulty lies in estimating the two terms of this expansion. For the first moment, we avoid a logarithmic loss near collisions
by comparing the batch and reference densities in \eqref{eq:duality}.
Let $H(s)$ denote their unnormalized relative entropy when both
systems start from $\omega(t_m)^{\otimes p}$. By the Hellinger
inequality and the fourth moment estimate \eqref{eq:moment},
we bound the first moment in absolute value by $C\sqrt{H(s)}$.
Applying \eqref{eq:conditional} with $N=p$ then gives
$H(s)\le C\int_0^s\sqrt{H(r)}\dd r$, from which we obtain
$H(s)\le Cs^2$ and hence the $O(s)$ estimate in
Lemma~\ref{lem:linear}. For the weighted second moment, we split the integral according to
the minimum initial distance between vortices in a batch. When this distance is at most $\sqrt{s}$, the bound on $R_{t_m,s}$ is uniform in the separation, and the configurations in this region have Gaussian measure $O(s)$. For larger distances,  we use the synchronous coupling to cancel the Brownian increments in $Y_i-U_i$, thereby obtaining
the refined estimate for $R_{t_m,s}$ in Lemma~\ref{lem:motion}.
Combining the above two estimates, we obtain the $O(s)$ estimate
for the weighted second moment of $R_{t_m,s}$ in
Lemma~\ref{lem:secondmoment}.

Finally, both moment estimates are of order $s$, so integration over one refresh interval gives a batch error of order $\tau^2$. The resulting entropy inequality holds for every choice of the earlier partitions. By taking expectation over these partitions and iterating over $[0,T]$, we obtain the bound $C_T(N^{-1}+\tau)$ in Theorem~\ref{thm:main}.

\subsection{Related work}\label{sec:lit}
\subsubsection{Vortex models and their mean field limit}

The idea of representing viscous diffusion by random displacements of
vortices goes back to \cite{Chorin1973}. To regularize the singular
Biot--Savart kernel, vortex blob methods spread the circulation of
each point vortex over a small core. This idea has also inspired blob
methods for the aggregation equation \cite{CraigBertozzi2016} and for
linear and nonlinear diffusion \cite{CarrilloCraigPatacchini2019}.

For viscous flows, convergence of the random vortex method with
vortex blobs was established in \cite{Goodman1987,Long1988}.
In two dimensions, the analysis in \cite{Long1988} gives a nearly
optimal probabilistic error estimate. For inviscid flows, early
convergence results \cite{Hald1979} were followed by a systematic
analysis of high-order vortex methods
\cite{BealeMajda1982I,BealeMajda1982II}. The variable
blob method in \cite{Hou1990} allows the core size to vary and
converges for both the Euler and Navier--Stokes equations.
The convergence theory also extends to weak solutions of the 2D
Euler equations with vortex sheet data \cite{LiuXin1995}.

In the random vortex model \eqref{eq:full}, the mean field limit
admits a probabilistic formulation. Since the vortices are
exchangeable, weak convergence in probability of the empirical
vorticity to $\omega(t,x)\dd x$ is equivalent to weak convergence of
the joint law of any fixed $k$ vortices to $\omega(t)^{\otimes k}$
\cite{Sznitman1991}. This property is known as propagation of chaos.
An early derivation of the vorticity equation used a regularized
interaction \cite{MarchioroPulvirenti1982}.

A central question is whether one can establish convergence directly
for the singular Biot--Savart kernel \eqref{eq:kernel}. For inviscid
flows, \cite{GoodmanHouLowengrub1990,HouLowengrub1990}
proved convergence of the point vortex method for the Euler equations
in two and three dimensions, respectively. The analysis in
\cite{Schochet1996} covers periodic weak solutions in two dimensions.
In the mean field setting, the renormalized modulated energy method
of \cite{Serfaty2020} yields a quantitative estimate for the convergence
of point vortices to the 2D Euler equation. This approach was extended
to bounded vorticity in \cite{Rosenzweig2022}. For viscous flows, early proofs of propagation of chaos on path
space for the singular kernel required sufficiently large viscosity
\cite{Osada1986,Osada1987}. Using a compactness argument based on
entropy and Fisher information, 
\cite{FournierHaurayMischler2014} removed this restriction and
allowed for vortices of different circulations.

A breakthrough in the quantitative mean field limit came in \cite{JabinWang2018},
where they combined relative entropy with an exponential law
of large numbers to prove propagation of chaos on the torus for a
class of $W^{-1,\infty}$ kernels that includes the periodic
Biot--Savart kernel. For the vortex model with product initial data,
they obtained an $O(N^{-1})$ bound on the normalized relative entropy. This bound was made uniform in time in
\cite{GuillinLeBrisMonmarche2025}. Building on the BBGKY
hierarchy approach of \cite{Lacker2023}, the analysis in
\cite{Wang2026Sharp} gives the sharp $O_k(N^{-2})$ bound on
the relative entropy of the $k$-particle marginal in the weak
interaction regime. Moreover, by establishing estimates on the logarithmic
derivatives of the vorticity, 
\cite{FengWang2026Whole} extended the $O(N^{-1})$ relative
entropy estimate to the whole space $\R^2$ and further
generalized this result to general circulations in
\cite{FengWang2026General}. More recently, \cite{BreschDuerinckxJabin2024}
developed a duality method based on a hierarchy of dual correlations to establish mean field limits
for a broader class of singular interaction kernels,
including the Biot--Savart kernel.

For broader accounts of mean field limits and their probabilistic
and kinetic formulations, we refer to the surveys
\cite{Golse2016Review,Jabin2014Review,JabinWang2017Review,ChaintronDiez2022I,ChaintronDiez2022}.

\subsubsection{Random batch method}
Owing to its simplicity and computational efficiency, the RBM has found applications in consensus-based optimization  \cite{CarrilloJinLiZhu2021,KoHaJinKim2022}, molecular dynamics \cite{GaoEtAl2026,JinLiXuZhao2021,LiangEtAl2022}, Monte Carlo sampling \cite{LiXuZhao2020}, kinetic theory \cite{CarrilloHuangLi2026,CarrilloJinTang2022,DuLi2024,DuLiXieYu2025}, quantum dynamics \cite{GolseJinPaul2021}, and models of collective behavior \cite{HaJinKimKo2021,JinWangWang2026,WangLin2025}. Variants of the method allow for L\'evy noise \cite{LiuWang2025Levy} or sampling with replacement \cite{CaiLiuWang2026}.

From a theoretical point of view, it is also of interest to
understand the convergence of the RBM and quantify its
approximation error. In the original work \cite{JinLiLiu2020}, they
established a strong error estimate
\[
\sup_{t\ge0}\|\widetilde X^i(t)-X^i(t)\|_{L^2(\Omega)}\le C\sqrt{\tau/(p-1)+\tau^2}
\] for smooth interaction kernels. Subsequent work extended the analysis to particles of different species and weights \cite{JinLiLiu2021} and to second order systems \cite{JinLiSun2022}. For sampling, the main concern is the accuracy of the method over long times. This led to the study of geometric ergodicity in \cite{JinLiYeZhou2023} and of the effect of time discretization on sampling errors in \cite{YeZhou2024}.

Beyond its numerical analysis, the RBM can also be viewed
as an interesting particle model in its own right and enjoys
the asymptotic-preserving (AP) property with respect to the
mean field limit.
For regular interactions, \cite{JinLi2022}
first took the limit $N\to\infty$ at fixed $p$ and $\tau$,
obtaining a discrete mean field evolution in which chaos is
imposed at each refresh time.
They further proved that, as $\tau\to0$, this discrete evolution
converges in $W_1$ to the solution of the nonlinear
Fokker--Planck equation associated with the original
interacting particle system. To measure the combined effect of finite $N$ and positive $\tau$, \cite{HuangJinLi2025} compared the joint law of the RBM directly with the tensorized solution of the mean field equation. For the Euler--Maruyama discretization with regular interactions, they obtained the normalized relative entropy bound of order $N^{-1}+\tau^2$. Under suitable confinement and weak interaction assumptions, this bound and the resulting Wasserstein error of order $N^{-1/2}+\tau$ for fixed marginals hold uniformly in time. Moreover, \cite{LiWangJin2025} studied the BBGKY
hierarchy for the RBM with continuous evolution within each
batch and obtained the sharp estimate
$O(k^2/N^2+k\tau^2)$ for the relative entropy of the
$k$-particle marginal under smooth interaction kernels.

For the random vortex model with the Biot--Savart kernel \eqref{eq:kernel}, the preceding estimates for smooth interactions do not apply directly. One way to regularize the interaction is to replace each point vortex by a blob of radius $\varepsilon$. In \cite{Huang2026}, the normalized relative entropy with respect to the regularized product law is bounded by $C_T(N^{-1}+\varepsilon^{-4}\tau^2)$. The factor $\varepsilon^{-4}$ prevents us from passing to the limit $\varepsilon\to0$ at fixed $\tau$. More recently, \cite{HuYangChenZhang2026}
employed a similar blob regularization technique to study
the RBM for particle systems with Coulomb interactions. Here we retain the singular kernel \eqref{eq:kernel} at every $N$. Theorem~\ref{thm:main} bounds the expected relative entropy conditional on the partition history by $C_T(N^{-1}+\tau)$. The estimate for the averaged law follows by convexity.

\subsection{Organization}
In Section~\ref{sec:entropy}, we derive a relative entropy
inequality for each fixed partition history and decompose the drift contribution using McKean--Vlasov reference particles. In Section~\ref{sec:first}, we average the reference interaction term over the new partition. In Section~\ref{sec:second}, we estimate the batch correction term for each fixed partition. Finally, in Section~\ref{sec:conclusion}, we average over the
earlier partitions, iterate the estimate and prove the two
corollaries.

\section{Relative entropy on a single refresh interval}\label{sec:entropy}
In this section, we derive the relative entropy inequality in
Proposition~\ref{prop:batch-entropy} for a fixed partition on a
single refresh interval. Starting from the Liouville equation,
we exploit the antisymmetry of the Biot--Savart kernel
\eqref{eq:kernel} to cancel the singularity in the drift
contribution. We then introduce a synchronous coupling between
the batch particles $Y$ and the McKean--Vlasov reference
particles $U$ to separate the mean field error from the error
due to the RBM.

We first introduce some notation that will be used throughout
Sections~\ref{sec:entropy}--\ref{sec:second}. We use $s$ for the elapsed time in the integrals over $[t_m,t]$, so that
\[
 t_m\le t\le\min\{t_{m+1},T\},\qquad 0\le s\le t-t_m .
\]
We evaluate the integrands at time $t_m+s$.
We fix all partitions drawn before $t_m$ and write $\boldsymbol{\xi}=\boldsymbol{\xi}_m$ for the current
partition and $\xi(i)$ for the batch containing particle $i$.
We use $\E_{\boldsymbol{\xi}}$ to denote expectation over
the current partition alone. Since random reshuffling does not change the particle
positions and the partitions are mutually independent
and independent of the initial positions and Brownian
motions, we have
\[
\begin{aligned}
 \widetilde F^{N,\boldsymbol{\Xi}}(t_m)
 &=\widetilde F^{N,(\boldsymbol{\xi}_0,\ldots,
 \boldsymbol{\xi}_{m-1})}(t_m),\\
 \widetilde F^{N,\boldsymbol{\Xi}}(t_m+s)
 &=\widetilde F^{N,(\boldsymbol{\xi}_0,\ldots,
 \boldsymbol{\xi}_{m-1},\boldsymbol{\xi})}(t_m+s),
 \qquad 0<s\le t-t_m.
\end{aligned}
\]
In particular, the joint density
$\widetilde F^{N,\boldsymbol{\Xi}}(t_m)$ is independent
of the current partition $\boldsymbol{\xi}$. We will exploit this independence by expressing the drift
contribution in terms of the particle positions at $t_m$,
where the unbiasedness property \eqref{eq:unbiased} applies.

\subsection{The Liouville equation and the evolution of relative entropy}
Applying It\^o's formula to the RBM particle system \eqref{eq:rbm} with the partition $\boldsymbol{\xi}$ fixed, one concludes that the joint law of the particles, with density $\widetilde F^{N,\boldsymbol{\Xi}}(t_m+s)$, solves the following Liouville equation in the sense of distributions:
\begin{equation}\label{eq:fp}
 \partial_s\widetilde F^{N,\boldsymbol{\Xi}}
 +\frac1{p-1}\sum_{i=1}^N\sum_{\substack{j\in\xi(i)\\j\ne i}}
 \nabla_{x_i}\cdot\big(K(x_i-x_j)\widetilde F^{N,\boldsymbol{\Xi}}\big)
 =\nu\sum_{i=1}^N\Delta_{x_i}\widetilde F^{N,\boldsymbol{\Xi}}.
\end{equation}
As for the limiting equation \eqref{eq:ns}, a straightforward calculation shows that the tensorized density $\omega(t_m+s)^{\otimes N}$ satisfies the following PDE:
\begin{equation}\label{eq:product-liouville}
 \partial_s\omega^{\otimes N}
 +\sum_{i=1}^N\nabla_{x_i}\cdot\big[(K*\omega)(x_i)\,\omega^{\otimes N}\big]
 =\nu\sum_{i=1}^N\Delta_{x_i}\omega^{\otimes N}.
\end{equation}
The initial densities in \eqref{eq:fp} and \eqref{eq:product-liouville} at $s=0$ are $\widetilde F^{N,\boldsymbol{\Xi}}(t_m)$ and $\omega(t_m)^{\otimes N}$, respectively.

We use \eqref{eq:fp} and \eqref{eq:product-liouville} to derive the evolution of the normalized relative entropy.

\begin{proposition}[Time evolution of relative entropy for a fixed partition]\label{prop:balance} 
Under the assumptions of Theorem~\ref{thm:main}, fix the partition $\boldsymbol{\xi}$ drawn at $t_m$. Then for almost every $s\in(0,t-t_m)$,
\begin{equation}\label{eq:entropy-derivative}
\begin{aligned}
 &\frac{\mathrm d}{\mathrm ds}\cH_N\big(\widetilde F^{N,\boldsymbol{\Xi}}\mid\omega^{\otimes N}\big)
 =-\frac{\nu}{N}\sum_{i=1}^N\int \widetilde F^{N,\boldsymbol{\Xi}}
 \left|\nabla_{x_i}\log\frac{\widetilde F^{N,\boldsymbol{\Xi}}}{\omega^{\otimes N}}\right|^2\dd X^N\\
 &\quad+\frac1N\sum_{i=1}^N\int \widetilde F^{N,\boldsymbol{\Xi}}
 \bigg[(K*\omega)(x_i)-\frac1{p-1}
 \sum_{\substack{j\in\xi(i)\\j\ne i}}K(x_i-x_j)\bigg]
 \cdot\nabla\log\omega(x_i)\dd X^N .
\end{aligned}
\end{equation}
\end{proposition}

\begin{proof}
Differentiating \eqref{eq:normentropy} with respect to $s$ and substituting \eqref{eq:fp} and \eqref{eq:product-liouville}, we obtain
\[
\begin{aligned}
 &\frac{\mathrm d}{\mathrm ds}\cH_N\big(\widetilde F^{N,\boldsymbol{\Xi}}\mid\omega^{\otimes N}\big)\\
 &=\frac1N\int\partial_s\widetilde F^{N,\boldsymbol{\Xi}}
       \left(1+\log\frac{\widetilde F^{N,\boldsymbol{\Xi}}}{\omega^{\otimes N}}\right)\dd X^N
       -\frac1N\int\frac{\widetilde F^{N,\boldsymbol{\Xi}}}{\omega^{\otimes N}}\,\partial_s\omega^{\otimes N}\dd X^N\\
 &=\frac{\nu}{N}\sum_{i=1}^N\int\left[
       \Delta_{x_i}\widetilde F^{N,\boldsymbol{\Xi}}\left(1+\log\frac{\widetilde F^{N,\boldsymbol{\Xi}}}{\omega^{\otimes N}}\right)
        -\frac{\widetilde F^{N,\boldsymbol{\Xi}}}{\omega^{\otimes N}}\,\Delta_{x_i}\omega^{\otimes N}\right]\dd X^N\\
 &\quad-\frac1{N(p-1)}\sum_{i=1}^N\sum_{\substack{j\in\xi(i)\\j\ne i}}
        \int K(x_i-x_j)\cdot\nabla_{x_i}\widetilde F^{N,\boldsymbol{\Xi}}
             \left(1+\log\frac{\widetilde F^{N,\boldsymbol{\Xi}}}{\omega^{\otimes N}}\right)\dd X^N\\
 &\quad+\frac1N\sum_{i=1}^N\int \widetilde F^{N,\boldsymbol{\Xi}}
        (K*\omega)(x_i)\cdot\nabla\log\omega(x_i)\dd X^N .
\end{aligned}
\]
Integrating the two diffusion terms by parts in $x_i$ gives the negative square in \eqref{eq:entropy-derivative}. For the particle drift, one can use
\[
 \left(1+\log\frac{\widetilde F^{N,\boldsymbol{\Xi}}}{\omega^{\otimes N}}\right)\nabla_{x_i}\widetilde F^{N,\boldsymbol{\Xi}}
 =\nabla_{x_i}\left(\widetilde F^{N,\boldsymbol{\Xi}}\log\frac{\widetilde F^{N,\boldsymbol{\Xi}}}{\omega^{\otimes N}}\right)
    +\widetilde F^{N,\boldsymbol{\Xi}}\nabla\log\omega(x_i).
\]
After summing over the interacting pairs, integration by parts eliminates the first term because the batch drift is divergence free. Combining the second term with the reference drift gives \eqref{eq:entropy-derivative}.
\end{proof}

Following a similar idea to that in \cite{FengWang2026Whole}, one can symmetrize the drift term in \eqref{eq:entropy-derivative} by pairing the two orders of each interaction. For $t\in[0,T]$ and $x\ne y$, one can define
\begin{equation}\label{eq:W}
\begin{aligned}
 W_t(x,y)={}&\tfrac12 K(x-y)\cdot
   \big(\nabla\log\omega(t,x)-\nabla\log\omega(t,y)\big)\\
 &-\tfrac12 (K*\omega)(t,x)\cdot\nabla\log\omega(t,x)\\
 &-\tfrac12 (K*\omega)(t,y)\cdot\nabla\log\omega(t,y).
\end{aligned}
\end{equation}
We set $W_t(x,x)=0$. Since particle $i$ has exactly $p-1$ partners, we can distribute its mean field contribution equally among them. For $j\in\xi(i)$ with $i<j$, we also have $i\in\xi(j)$. Combining the two contributions and using $K(x_j-x_i)=-K(x_i-x_j)$ gives
\[
\begin{aligned}
W_t(x_i,x_j)
 &=\tfrac12\big[K(x_i-x_j)-(K*\omega)(t,x_i)\big]\cdot\nabla\log\omega(t,x_i)\\
 &\quad+\tfrac12\big[K(x_j-x_i)-(K*\omega)(t,x_j)\big]\cdot\nabla\log\omega(t,x_j).
\end{aligned}
\]
Summing over $i<j$ within each batch and substituting into \eqref{eq:entropy-derivative}, we obtain
\begin{equation}\label{eq:D}
\begin{aligned}
 &\frac{\mathrm d}{\mathrm ds}\cH_N\big(\widetilde F^{N,\boldsymbol{\Xi}}\mid\omega^{\otimes N}\big)
 =-\frac{\nu}{N}\sum_{i=1}^N\int \widetilde F^{N,\boldsymbol{\Xi}}
 \left|\nabla_{x_i}\log\frac{\widetilde F^{N,\boldsymbol{\Xi}}}{\omega^{\otimes N}}\right|^2\dd X^N\\
 &\quad-\frac{2}{N(p-1)}\int \widetilde F^{N,\boldsymbol{\Xi}}
 \sum_{i=1}^N\sum_{\substack{j\in\xi(i)\\j>i}}W_{t_m+s}(x_i,x_j)\dd X^N .
\end{aligned}
\end{equation}

\subsection{Properties of \texorpdfstring{$W_t$}{W(t)}}\label{sec:regularity}
In this subsection, we first recall the cancellation properties
and growth estimate for $W_t$ established in
\cite{FengWang2026Whole}. We then derive a gradient estimate
for $W_t$, which will be used in Section~\ref{sec:second}
to compare $W_t$ along different particle trajectories. Throughout the proof, $C$ may depend on $T,\nu,p$ and $\omega_0$ and may change from line to line. Any dependence on $N$ is indicated explicitly.

Under Assumption~\ref{ass:initial}, for every $t\in[0,T]$ 
one has
\begin{equation}\label{eq:velocity}
 \|(K*\omega)(t,\cdot)\|_\infty+\|\nabla(K*\omega)(t,\cdot)\|_\infty
 +\|\nabla^2(K*\omega)(t,\cdot)\|_\infty\le C .
\end{equation}
Moreover, the function $W_t$ defined in \eqref{eq:W} satisfies the following cancellation identities and growth bound
\begin{equation}\label{eq:center}
\begin{aligned}
 \int_{\R^2}W_t(x,y)\omega(t,y)\dd y&=0\quad\text{for every }x,\\
 \int_{\R^2}W_t(x,y)\omega(t,x)\dd x&=0\quad\text{for every }y,\\
 \sup_{y\in\R^2}|W_t(x,y)|&\le C(1+|x|^2).
\end{aligned}
\end{equation}
These properties allow us to apply the exponential law of large numbers in Section~\ref{sec:first}. The following lemma further characterizes the singular behavior
of the gradient of $W_t$ near the diagonal.

\begin{lemma}\label{lem:W}
Under Assumption~\ref{ass:initial}, for $0\le t\le T$ and $x\ne y$,
\begin{equation}\label{eq:gradW}
 |\nabla_{x,y}W_t(x,y)|
 \le C\,\frac{1+|x|^2+|y|^2}{1\wedge |x-y|}.
\end{equation}
\end{lemma}

\begin{proof}
Differentiating the first term of \eqref{eq:W} before taking absolute values gives
\[
\begin{aligned}
 &\big|\nabla_x\big[K(x-y)\cdot
    (\nabla\log\omega(t,x)-\nabla\log\omega(t,y))\big]\big|\\
 &\quad\le |\nabla K(x-y)|\,|\nabla\log\omega(t,x)-\nabla\log\omega(t,y)|\\
 &\qquad+|K(x-y)|\,|\nabla^2\log\omega(t,x)|.
\end{aligned}
\]
For $0<|x-y|\le1$, the mean value theorem and \eqref{eq:reg} give
\[
 |\nabla\log\omega(t,x)-\nabla\log\omega(t,y)|
 \le C|x-y|(1+|x|^2+|y|^2).
\]
The factor $|x-y|$ cancels one power of $|x-y|^{-1}$ in $|\nabla K(x-y)|\le C|x-y|^{-2}$. Thus both terms satisfy \eqref{eq:gradW} for $0<|x-y|\le1$. For $|x-y|>1$, the bound follows from \eqref{eq:reg} and the boundedness of $K$ and $\nabla K$ on this region. Finally, \eqref{eq:reg} and \eqref{eq:velocity} give $|\nabla_x\big[(K*\omega)(t,x)\cdot\nabla\log\omega(t,x)\big]|\le C(1+|x|^2)$. The bound for the derivative in $y$ follows by symmetry.
\end{proof}

\subsection{The batch flow and the duality formula}\label{sec:justification}
In this subsection, we derive the relative entropy inequality in
Proposition~\ref{prop:batch-entropy}. At time $t_m$, we can average the sum over pairs in \eqref{eq:D} over the new partition while keeping the particle positions fixed, as in \eqref{eq:unbiased}. For $s>0$, however, two particles in the same batch have already interacted throughout $[t_m,t_m+s]$. The partition thus determines both the pairs in the sum and the density $\widetilde F^{N,\boldsymbol{\Xi}}(t_m+s)$ against which we integrate it. Averaging the sum alone would ignore this dependence.

We therefore condition on the positions at $t_m$, whose joint density $\widetilde F^{N,\boldsymbol{\Xi}}(t_m)$ is independent of the new partition. Given these positions, we can evaluate the contribution of a selected pair by following only the $p$ particles in its batch for time $s$ and averaging over their Brownian increments. This representation will allow us to separate the effect of selecting a pair from that of its subsequent motion within the batch.

Fix a batch $\xi(i)=\{i_1,\ldots,i_p\}$ with $i_1<\cdots<i_p$. From the configuration $X^N=(x_1,\ldots,x_N)$ at $t_m$, we select the positions in this batch and write
\[
 Z=(z_1,\ldots,z_p)=X_{\xi(i)}=(x_{i_1},\ldots,x_{i_p}).
\]
Within this batch, we use local labels and write $B_s^a$ for
the increment $B^{i_a}_{t_m+s}-B^{i_a}_{t_m}$ of the Brownian
motion in \eqref{eq:rbm}. In terms of the elapsed time $s$,
the batch particles satisfy the SDE
\begin{equation}\label{eq:Y}
 \mathrm dY_a=\frac1{p-1}\sum_{b\ne a}K(Y_a-Y_b)\dd s
 +\sqrt{2\nu}\dd B_s^a,\qquad Y_a(0)=z_a,\quad 1\le a\le p.
\end{equation}
We write $Y_a(s;Z)$ for the position of particle $i_a$ at
$t_m+s$ to indicate its dependence on all starting positions
in the batch. We will use the following fourth moment estimate
in both Sections~\ref{sec:linear} and~\ref{sec:quadratic}.

\begin{proposition}\label{prop:conditional}
For any distinct starting points $z_1,\ldots,z_p$, equation \eqref{eq:Y} has a unique global strong solution $Y(s;Z)=(Y_1(s;Z),\ldots,Y_p(s;Z))$ whose particles almost surely never collide. With $|Z|^2=\sum_{a=1}^p|z_a|^2$, we have, for $0\le s\le T$,
\begin{equation}\label{eq:moment}
 \E(1+|Y(s;Z)|^2)^2\le C(1+|Z|^2)^2 .
\end{equation}
\end{proposition}

\begin{proof}
The coefficients of \eqref{eq:Y} are locally Lipschitz away from
collisions, so a unique strong solution exists up to the first
collision or explosion. To control the distances between particles, one can consider the interaction energy
\[
 L(Z)=-\sum_{1\le a<b\le p}\log|z_a-z_b|.
\]
By \eqref{eq:kernel}, the drift of particle $a$ satisfies
\[
 \frac{1}{p-1}\sum_{b\ne a}K(z_a-z_b)
 =-\frac{1}{2\pi(p-1)}\bigl(\nabla_{z_a}L(Z)\bigr)^\perp
\]
and is therefore orthogonal to $\nabla_{z_a}L(Z)$. Moreover,
$\Delta_{z_a}L(Z)=0$ away from collisions since $\log|z|$ is
harmonic on $\R^2\setminus\{0\}$. Applying It\^o's formula, one has
\[
 \mathrm dL(Y(s;Z))
 =\sqrt{2\nu}\sum_{a=1}^p
 \nabla_{z_a}L(Y(s;Z))\cdot\mathrm dB_s^a .
\]
Thus $L(Y(s;Z))$ is a local martingale up to the lifetime of the
solution.

To control the positions, we apply It\^o's formula to $|Y(s;Z)|^2$.
By the oddness of $K$ and the identity $z\cdot K(z)=0$, the two
drift contributions from each pair cancel. We obtain
\begin{equation}\label{eq:Q}
\begin{aligned}
 \mathrm d|Y(s;Z)|^2
 &=4\nu p\dd s+2\sqrt{2\nu}\sum_{a=1}^p Y_a(s;Z)\cdot\mathrm d B_s^a,\\
 \mathrm d[|Y(\cdot;Z)|^2]_s&=8\nu |Y(s;Z)|^2\dd s .
\end{aligned}
\end{equation}
Since $L$ is unbounded below at large separations, we combine it
with the squared norm and introduce the Lyapunov function
\[
 V(Z)=|Z|^2+L(Z)+C_p .
\]
Using $\log r\le\varepsilon r^2+C_\varepsilon$ for $r>0$ with
$\varepsilon$ sufficiently small, we can choose $C_p$ so that
$V(Z)\ge 1+\tfrac12|Z|^2$. Moreover, $V(Z)$ tends to infinity
as two particles approach each other in a bounded region.
Consequently, each sublevel set of $V$ is compact and stays a
positive distance from the collision set.

For each integer $n>V(Z)$, we define the stopping time
\[
 \sigma_n=\inf\{s\ge0:V(Y(s;Z))\ge n\}.
\]
Up to $\sigma_n$, the integrands in both stochastic integrals
are bounded. Combining the evolution of $L(Y(s;Z))$ with
\eqref{eq:Q} and taking expectations at $s\wedge\sigma_n$, we obtain
\[
 \E\big[V(Y(s\wedge\sigma_n;Z))\big]
 =V(Z)+4\nu p\,\E[s\wedge\sigma_n]
 \le V(Z)+4\nu p s .
\]
On $\{\sigma_n\le s\}$, continuity gives $V(Y(\sigma_n;Z))=n$.
Since $V$ is nonnegative, it follows that
\[
 n\,\mathbb P(\sigma_n\le s)
 \le \E\big[V(Y(s\wedge\sigma_n;Z))\big]
 \le V(Z)+4\nu p s .
\]
The stopping times $\sigma_n$ are increasing. Hence, for every
finite $s\ge0$,
\[
 \mathbb P\left(\lim_{n\to\infty}\sigma_n\le s\right)
 =\lim_{n\to\infty}\mathbb P(\sigma_n\le s)=0 .
\]
This rules out both collisions and explosion in finite time and
establishes global existence and pathwise uniqueness.

Finally, by \eqref{eq:Q}, the drift of $(1+|Y(s;Z)|^2)^2$ is
$8\nu[p+(p+1)|Y(s;Z)|^2]$. Applying Gronwall's inequality up to
$\sigma_n$ and then Fatou's lemma as $n\to\infty$ gives
\eqref{eq:moment}.
\end{proof}
At each refresh time, particles from different batches may become
partners. To apply Proposition~\ref{prop:conditional} again, we
show that all particle positions are almost surely distinct at
that time.

\begin{corollary}\label{cor:rbm-density}
Under the assumptions of Theorem~\ref{thm:main}, for every fixed
partition history, \eqref{eq:rbm} admits a unique global strong
solution. Almost surely, no two particles in the same batch collide
during a refresh interval. For $0\le t\le T$, the joint law has a
density satisfying
\[
 \|\widetilde F^{N,\boldsymbol{\Xi}}(t)\|_\infty
 \le \|\omega_0\|_\infty^N,
 \qquad
 \cH_N\big(\widetilde F^{N,\boldsymbol{\Xi}}(t)
           \mid\omega(t)^{\otimes N}\big)<\infty .
\]
\end{corollary}
\begin{proof}
Suppose that the joint density at $t_m$ is bounded.
By Proposition~\ref{prop:conditional} and Fubini's theorem,
for almost every realization of the Brownian increments,
the batch dynamics are well defined for almost every
initial configuration. After subtracting the additive noise,
standard ODE theory gives an injective $C^1$ flow on the
open set of initial configurations avoiding collisions
within batches.

Since the Biot--Savart kernel is divergence free,
the flow preserves volume. By a change of variables
and averaging over the Brownian increments, we obtain
\[
 \|\widetilde F^{N,\boldsymbol{\Xi}}(t_m+s)\|_\infty
 \le \|\widetilde F^{N,\boldsymbol{\Xi}}(t_m)\|_\infty.
\]
In particular, all particle positions are almost surely
distinct at the next refresh time. Starting from
$\omega_0^{\otimes N}$, induction over the refresh intervals
gives the unique global strong solution and the desired
density bound.

Finally, summing \eqref{eq:Q} over all batches and taking
expectations yields
\[
 \int |X^N|^2\widetilde F^{N,\boldsymbol{\Xi}}(t,X^N)\dd X^N
 =N\int_{\R^2}|x|^2\omega_0(x)\dd x+4\nu Nt.
\]
Together with the Gaussian lower bound in \eqref{eq:reg},
the density and second moment bounds imply the finiteness
of the relative entropy.
\end{proof}
Integrating \eqref{eq:D} from $0$ to $t-t_m$ and dropping the nonpositive dissipation term, we obtain
\begin{equation}\label{eq:conditional}
\begin{aligned}
 &\cH_N\big(\widetilde F^{N,\boldsymbol{\Xi}}(t)\mid\omega(t)^{\otimes N}\big)
 \le\cH_N\big(\widetilde F^{N,\boldsymbol{\Xi}}(t_m)\mid\omega(t_m)^{\otimes N}\big)\\
 &\quad-\frac{2}{N(p-1)}\int_0^{t-t_m}\int\widetilde F^{N,\boldsymbol{\Xi}}(t_m+s,X^N)
 \sum_{i=1}^N\sum_{\substack{j\in\xi(i)\\j>i}}W_{t_m+s}(x_i,x_j)\dd X^N\dd s .
\end{aligned}
\end{equation}
To estimate \eqref{eq:conditional}, we use the duality formula
for the Liouville equation to pull the integral back to $t_m$,
when the particle positions are independent of the new partition. We suppress the
dependence on $\boldsymbol{\xi}$ and write $Y(s;Z)$ for the motion
of one batch and $Y(s;X^N)$ for the positions of all $N$ particles
in their original order. Solving \eqref{eq:Y} in each batch
$\xi(i)=\{i_1,\ldots,i_p\}$ with $i_1<\cdots<i_p$ gives
\[
 Y_{i_a}(s;X^N)=Y_a(s;X_{\xi(i)}),\qquad 1\le a\le p .
\]
Conditioning on the positions at $t_m$, which are independent of the new partition, and averaging over the Brownian increments gives, for each integrable test function $\psi$,
\begin{equation}\label{eq:batch-duality}
\begin{aligned}
 &\int \widetilde F^{N,\boldsymbol{\Xi}}(t_m+s,X^N)\,\psi(X^N)\dd X^N\\
 &\qquad=\int\widetilde F^{N,\boldsymbol{\Xi}}(t_m,X^N)\,
     \E\big[\psi(Y(s;X^N))\big]\dd X^N .
\end{aligned}
\end{equation}
For a pair $i_a,i_b\in\xi(i)$ with $a<b$, take $\psi(X^N)=W_{t_m+s}(x_{i_a},x_{i_b})$. This choice is admissible by \eqref{eq:center}, \eqref{eq:moment} and the finite second moment of the initial law. Only the motion of the $p$ particles in $\xi(i)$ enters the expectation. Thus the duality formula for each pair in \eqref{eq:conditional} reads
\begin{equation}\label{eq:pullback}
\begin{aligned}
 &\int \widetilde F^{N,\boldsymbol{\Xi}}(t_m+s,X^N)
           W_{t_m+s}(x_{i_a},x_{i_b})\dd X^N\\
 &=\int \widetilde F^{N,\boldsymbol{\Xi}}(t_m,X^N)\,
       \E\big[W_{t_m+s}(Y_a(s;X_{\xi(i)}),Y_b(s;X_{\xi(i)}))\big]\dd X^N .
\end{aligned}
\end{equation}
On the right-hand side of \eqref{eq:pullback}, the joint density
at $t_m$ is independent of the current partition
$\boldsymbol{\xi}$. However, the trajectories $Y_a$ and $Y_b$
still depend on the initial positions of all the particles
in the batch $\xi(i)$. To further separate the dependence on
the random partition, we couple $Y_a$ with the McKean--Vlasov reference particle $U_a$
using the same initial position and Brownian motion by
\begin{equation}\label{eq:U}
 \mathrm dU_a=(K*\omega)(t_m+s,U_a)\dd s
 +\sqrt{2\nu}\dd B_s^a,\qquad
 U_a(0)=z_a,\quad 1\le a\le p.
\end{equation}
Since $U_a$ depends on $Z$ only through $z_a$, we write
$U_a(s;z_a)$ and decompose the expectation in
\eqref{eq:pullback} as
\[
\begin{aligned}
&\E\big[W_{t_m+s}(U_a(s;z_a),U_b(s;z_b))\big]\\
&\quad+\E\big[
W_{t_m+s}(Y_a(s;Z),Y_b(s;Z))
-W_{t_m+s}(U_a(s;z_a),U_b(s;z_b))
\big].
\end{aligned}
\]
The first term depends only on the two initial positions
$z_a$ and $z_b$, which allows us to average the corresponding
sum over the random partition using \eqref{eq:unbiased}.
For the second term, the synchronous coupling cancels
the Brownian increments in $Y_a-U_a$. Moreover, comparing
the two trajectories at the same time allows us to use
the spatial gradient estimate \eqref{eq:gradW} without
involving time derivatives of $W_t$.

Based on this decomposition, we obtain the following
relative entropy inequality.
\begin{proposition}[Relative entropy inequality for a fixed partition]\label{prop:batch-entropy}
Under the assumptions of Theorem~\ref{thm:main}, fix the partition $\boldsymbol{\xi}$ drawn at $t_m$ and let $t_m\le t\le\min\{t_{m+1},T\}$. For $0\le s\le t-t_m$ and $x\ne y$, define the mean of $W_{t_m+s}$ along two independent reference particles by
\begin{equation}\label{eq:Wbar}
 \overline W_{t_m,s}(x,y)=
 \E\big[W_{t_m+s}(U_a(s;x),U_b(s;y))\big],\qquad 1\le a<b\le p,
\end{equation}
and set $\overline W_{t_m,s}(x,x)=0$. For distinct starting positions $Z$, define the signed difference between the batch and reference contributions by
\begin{equation}\label{eq:R}
\begin{aligned}
 R_{t_m,s}(Z)
 &=-\frac{2}{p-1}\sum_{1\le a<b\le p}\E\big[
 W_{t_m+s}(Y_a(s;Z),Y_b(s;Z))\\
 &\hspace{37mm}{}-W_{t_m+s}(U_a(s;z_a),U_b(s;z_b))\big].
\end{aligned}
\end{equation}
In \eqref{eq:Wbar} and \eqref{eq:R}, the expectation is taken over the Brownian increments on $[t_m,t_m+s]$ with the starting positions and the partition fixed. The normalized relative entropy then satisfies
\begin{equation}\label{eq:terms}
\begin{aligned}
 &\cH_N\big(\widetilde F^{N,\boldsymbol{\Xi}}(t)\mid\omega(t)^{\otimes N}\big)
      -\cH_N\big(\widetilde F^{N,\boldsymbol{\Xi}}(t_m)\mid\omega(t_m)^{\otimes N}\big)\\
 &\le-\frac{2}{N(p-1)}\int_0^{t-t_m}\int\widetilde F^{N,\boldsymbol{\Xi}}(t_m,X^N)
   \sum_{i=1}^N\sum_{\substack{j\in\xi(i)\\j>i}}
       \overline W_{t_m,s}(x_i,x_j)\dd X^N\dd s\\
 &\quad+\frac{1}{Np}\int_0^{t-t_m}\int\widetilde F^{N,\boldsymbol{\Xi}}(t_m,X^N)
       \sum_{i=1}^N R_{t_m,s}(X_{\xi(i)})\dd X^N\dd s .
\end{aligned}
\end{equation}
\end{proposition}
\begin{proof}
Applying the duality formula \eqref{eq:pullback} to each
interacting pair in \eqref{eq:conditional} and using the
decomposition above, we obtain the first term on the
right hand side of \eqref{eq:terms} directly from
\eqref{eq:Wbar}.

For the remaining term, we first sum over all unordered
pairs within each batch. By the definition of $R_{t_m,s}$
in \eqref{eq:R}, the contribution of a single batch $\xi(i)$,
including the normalization factor $1/N$, is
$R_{t_m,s}(X_{\xi(i)})/N$.
Since $\xi(j)=\xi(i)$ for every $j\in\xi(i)$ and each batch
contains exactly $p$ particles, we have
\[
 \frac1N R_{t_m,s}(X_{\xi(i)})
 =\frac1{Np}\sum_{j\in\xi(i)}
 R_{t_m,s}(X_{\xi(j)}).
\]
Summing this identity over the $N/p$ disjoint batches,
we count each particle exactly once on the right-hand side.
This gives the second term in \eqref{eq:terms} and completes
the proof.
\end{proof}
We refer to the two terms on the right hand side of
\eqref{eq:terms} as the reference interaction term and
the batch correction term, respectively. We estimate
these two terms in Sections~\ref{sec:first}
and~\ref{sec:second}.
\section{Estimate of the reference interaction term}\label{sec:first}
In this section, we estimate the reference interaction term in \eqref{eq:terms} by averaging over the partition drawn at $t_m$. Since $\overline W_{t_m,s}$ depends only on the two starting positions, this average restores a sum over all pairs. To control the sum by an exponential law of large numbers, we first show that the cancellations of $W_{t_m+s}$ against $\omega(t_m+s)$ carry over to $\overline W_{t_m,s}$ against $\omega(t_m)$.

\begin{lemma}[Cancellation and growth of the reference interaction]\label{lem:transported}
For $0\le s\le t-t_m$, the function $\overline W_{t_m,s}$ defined in \eqref{eq:Wbar} is symmetric and satisfies
\begin{equation}\label{eq:transported}
\begin{aligned}
 \int_{\R^2}\overline W_{t_m,s}(x,y)\omega(t_m,y)\dd y&=0\quad\text{for every }x,\\
 \int_{\R^2}\overline W_{t_m,s}(x,y)\omega(t_m,x)\dd x&=0\quad\text{for every }y,\\
 \sup_{y\in\R^2}|\overline W_{t_m,s}(x,y)|&\le C(1+|x|^2).
\end{aligned}
\end{equation}
\end{lemma}
\begin{proof}
The symmetry of $\overline W_{t_m,s}$ follows from that of
$W_{t_m+s}$ and the independence of the Brownian motions.
By \eqref{eq:U} and \eqref{eq:ns}, if the initial position
of $U_b$ has density $\omega(t_m)$, then $U_b(s)$ has
density $\omega(t_m+s)$. Consequently, using \eqref{eq:center},
we obtain
\[
\begin{aligned}
&\int_{\R^2}\overline W_{t_m,s}(x,y)\omega(t_m,y)\dd y\\
&=\E\left[\int_{\R^2}
W_{t_m+s}(U_a(s;x),z)\omega(t_m+s,z)\dd z\right]=0.
\end{aligned}
\]
The second cancellation identity follows by symmetry.

Moreover, the boundedness of $K*\omega$ in \eqref{eq:velocity}
and the growth estimate in \eqref{eq:center} give
\[
 \sup_{y\in\R^2}|\overline W_{t_m,s}(x,y)|
 \le C\E\big[1+|U_a(s;x)|^2\big]
 \le C(1+|x|^2).
\]
This completes the proof.
\end{proof}
The cancellations in \eqref{eq:transported} allow us to use the exponential law of large numbers proved in \cite{JabinWang2018}. We recall its formulation on $\R^2$ from \cite{FengWang2026Whole}.

\begin{lemma}[Exponential law of large numbers]\label{lem:exp-lln}
Let $\mu$ be a probability density on $\R^2$ and let $\phi:\R^2\times\R^2\to\R$ be measurable and centered against $\mu$ in each variable separately. There exist universal constants $c_*,C_*>0$ such that if
\[
 \sup_{q\ge1}\frac{\|\sup_{y\in\R^2}|\phi(\cdot,y)|\|_{L^q(\mu)}}{q}\le c_*,
\]
then for every $N\ge2$,
\begin{equation}\label{eq:jw}
 \int \mu^{\otimes N}(X^N)\exp\left(\frac1N\sum_{i,j=1}^N
                  \phi(x_i,x_j)\right)\dd X^N\le C_* .
\end{equation}
Here $L^q(\mu)$ is taken with respect to $\mu(x)\dd x$, and the supremum over $y$ includes the diagonal value $\phi(x,x)$.
\end{lemma}

To apply Lemma~\ref{lem:exp-lln}, one can use the entropy inequality to pass from $\widetilde F^{N,\boldsymbol{\Xi}}(t_m)$ in \eqref{eq:terms} to the product density $\omega(t_m)^{\otimes N}$. For probability densities $F,P$ on $(\R^2)^N$, a measurable function $\Phi$ and $\eta>0$, this inequality reads
\begin{equation}\label{eq:gibbs}
\begin{aligned}
 &\frac1N\int F(X^N)\Phi(X^N)\dd X^N\\
 &\quad\le \frac1\eta\cH_N(F\mid P)
       +\frac{1}{\eta N}\log\int P(X^N)e^{\eta\Phi(X^N)}\dd X^N .
\end{aligned}
\end{equation}

We now combine the two lemmas with \eqref{eq:gibbs} to estimate the reference interaction term in \eqref{eq:terms}.

\begin{proposition}\label{prop:first}
For every $t\in[t_m,\min\{t_{m+1},T\}]$ and $0\le s\le t-t_m$, averaging over the current partition gives
\begin{equation}\label{eq:first}
\begin{aligned}
 &-\frac{2}{N(p-1)}\E_{\boldsymbol{\xi}}\!
 \left[\int\widetilde F^{N,\boldsymbol{\Xi}}(t_m,X^N)
 \sum_{i=1}^N\sum_{\substack{j\in\xi(i)\\j>i}}\overline W_{t_m,s}(x_i,x_j)\dd X^N\right]\\
 &\qquad\le C\cH_N\big(\widetilde F^{N,\boldsymbol{\Xi}}(t_m)\mid\omega(t_m)^{\otimes N}\big)+\frac CN .
\end{aligned}
\end{equation}
\end{proposition}

\begin{proof}
With the earlier partitions fixed, both the joint density
$\widetilde F^{N,\boldsymbol{\Xi}}(t_m)$ and the function
$\overline W_{t_m,s}$ are independent of the current
partition $\boldsymbol{\xi}$. We can therefore average
the sum over $\boldsymbol{\xi}$ for each fixed
configuration $X^N$. For a fixed label $i$, the other $p-1$ members of its batch are sampled uniformly from the $N-1$ remaining labels. Thus each pair $i<j$ occurs with probability $(p-1)/(N-1)$, and
\begin{equation}\label{eq:averaged}
\begin{aligned}
 &-\frac{2}{N(p-1)}\E_{\boldsymbol{\xi}}\!
 \left[\int\widetilde F^{N,\boldsymbol{\Xi}}(t_m,X^N)
 \sum_{i=1}^N\sum_{\substack{j\in\xi(i)\\j>i}}\overline W_{t_m,s}(x_i,x_j)\dd X^N\right]\\
 &\qquad=-\frac{2}{N(N-1)}
   \int\widetilde F^{N,\boldsymbol{\Xi}}(t_m,X^N)\sum_{1\le i<j\le N}\overline W_{t_m,s}(x_i,x_j)\dd X^N .
\end{aligned}
\end{equation}
We now apply \eqref{eq:gibbs} to the right hand side of \eqref{eq:averaged} with reference density $\omega(t_m)^{\otimes N}$. The resulting upper bound is
\[
\begin{aligned}
 &\frac1\eta\cH_N\big(\widetilde F^{N,\boldsymbol{\Xi}}(t_m)\mid\omega(t_m)^{\otimes N}\big)\\
 &\quad+\frac1{\eta N}\log\int\omega(t_m)^{\otimes N}(X^N)
 \exp\left(-\frac{2\eta}{N-1}\sum_{1\le i<j\le N}
 \overline W_{t_m,s}(x_i,x_j)\right)\dd X^N .
\end{aligned}
\]
Since $\overline W_{t_m,s}$ is symmetric and vanishes on the diagonal, the exponential integral has the form \eqref{eq:jw} with $\mu=\omega(t_m)$ and
\[
 \phi(x,y)=-\frac{\eta N}{N-1}\overline W_{t_m,s}(x,y).
\]
Lemma~\ref{lem:transported} gives both cancellations in Lemma~\ref{lem:exp-lln}. To verify the moment condition, one can set $\lambda=a_T/2$ and use the Gaussian upper bound in Lemma~\ref{lem:vorticity} to obtain
\[
 \int_{\R^2}e^{\lambda(1+|x|^2)}\omega(t_m,x)\dd x
 \le C_T e^\lambda\int_{\R^2}e^{-(a_T-\lambda)|x|^2}\dd x
 \le C .
\]
For $q\ge1$, applying $v^q\le(q/(e\lambda))^q e^{\lambda v}$ to $v=1+|x|^2$ gives
\[
 \big\|1+|x|^2\big\|_{L^q(\omega(t_m))}
 \le \frac{q}{e\lambda}
 \left(\int_{\R^2}e^{\lambda(1+|x|^2)}\omega(t_m,x)\dd x\right)^{1/q}
 \le Cq .
\]
Combining this estimate with \eqref{eq:transported} and $N/(N-1)\le2$, one can obtain
\[
 \sup_{q\ge1}\frac{\|\sup_{y\in\R^2}|\phi(\cdot,y)|\|_{L^q(\omega(t_m))}}{q}
 \le 2C\eta\sup_{q\ge1}\frac{\big\|1+|x|^2\big\|_{L^q(\omega(t_m))}}{q}
 \le C\eta .
\]
By choosing $\eta>0$ sufficiently small and independently of
$N,t_m,s$, one can conclude from Lemma~\ref{lem:exp-lln}
that the exponential integral is bounded by $C_*$.
This proves \eqref{eq:first}.

\end{proof}

\section{Estimate of the batch correction term}\label{sec:second}
In this section, we estimate the batch correction term
in \eqref{eq:terms} which measures the discrepancy between
the batch dynamics and the McKean--Vlasov dynamics over
$[t_m,t_m+s]$. Since the two motions start at the same positions, $R_{t_m,0}=0$. Our aim is to gain a factor of $s$ in the entropy estimate. For a fixed partition, Taylor expansion reduces the problem to two integrals over a single batch. We compare the two densities to estimate the linear term and couple the particle trajectories to control the quadratic remainder.

\subsection{Reduction to a single batch and Taylor expansion}
Even with all earlier partitions fixed, particles assigned
to different batches at $t_m$ may be correlated through
their previous interactions. We therefore apply the entropy
inequality \eqref{eq:gibbs} before averaging over the
current partition. Under the product measure
$\omega(t_m)^{\otimes N}$, particles in disjoint batches
are independent, which allows us to factorize the
exponential integral over the batches. The following proposition reduces the estimate at each time $t_m+s$ to a first moment and a weighted second moment under $\omega(t_m)^{\otimes p}$.

\begin{proposition}\label{prop:reduction}
Under the assumptions of Theorem~\ref{thm:main}, there exists $\eta_0>0$, independent of $N$ and the partition $\boldsymbol{\xi}$, such that for $0<\eta\le\eta_0$, $t_m\le t\le\min\{t_{m+1},T\}$ and $0\le s\le t-t_m$,
\begin{equation}\label{eq:factor}
\begin{aligned}
 &\frac1{Np}\int\widetilde F^{N,\boldsymbol{\Xi}}(t_m,X^N)
       \sum_{i=1}^N R_{t_m,s}(X_{\xi(i)})\dd X^N
 \le \frac1\eta\cH_N\big(\widetilde F^{N,\boldsymbol{\Xi}}(t_m)\mid\omega(t_m)^{\otimes N}\big)\\
 &\;+\frac1p\!\int\!\omega(t_m)^{\otimes p}(Z)R_{t_m,s}(Z)\dd Z
       +\frac{\eta}{2p}\!\int\!\omega(t_m)^{\otimes p}(Z)
          |R_{t_m,s}(Z)|^2e^{\eta|R_{t_m,s}(Z)|}\dd Z .
\end{aligned}
\end{equation}
\end{proposition}
\begin{proof}
We first establish the exponential integrability of
$R_{t_m,s}$. By the growth bound \eqref{eq:center},
the moment estimate \eqref{eq:moment} and the boundedness
of the drift in \eqref{eq:U}, we obtain
\begin{equation}\label{eq:crude}
 \frac{2}{p-1}\sum_{1\le a<b\le p}
 |W_{t_m+s}(z_a,z_b)|+|R_{t_m,s}(Z)|
 \le C(1+|Z|^2).
\end{equation}
Choosing $\eta_0>0$ such that $C\eta_0\le a_T/2$
and using the Gaussian upper bound in
Lemma~\ref{lem:vorticity}, we have, for $0<\eta\le\eta_0$,
\begin{equation}\label{eq:absorb}
 \omega(t_m)^{\otimes p}(Z)e^{\eta|R_{t_m,s}(Z)|}
 \le Ce^{-(a_T-C\eta)|Z|^2}
 \le Ce^{-a_T|Z|^2/2}.
\end{equation}

For a fixed partition $\boldsymbol{\xi}$, we apply
the entropy inequality \eqref{eq:gibbs} with
$F=\widetilde F^{N,\boldsymbol{\Xi}}(t_m)$,
$P=\omega(t_m)^{\otimes N}$ and
\[
 \Phi(X^N)=\frac1p\sum_{i=1}^N
 R_{t_m,s}(X_{\xi(i)}).
\]
Since $\xi(j)=\xi(i)$ for every $j\in\xi(i)$, the factor
$1/p$ ensures that each batch contributes exactly once
to $\Phi$. Under the product measure $\omega(t_m)^{\otimes N}$,
the contributions of the $N/p$ disjoint batches are
independent and identically distributed. Consequently,
the logarithmic term in \eqref{eq:gibbs} reduces to
\[
\begin{aligned}
 &\frac1{\eta N}\log
 \int\omega(t_m)^{\otimes N}(X^N)
 \exp\left(\frac{\eta}{p}\sum_{i=1}^N
 R_{t_m,s}(X_{\xi(i)})\right)\dd X^N\\
 &\quad=\frac1{\eta N}\log\left[
 \left(\int\omega(t_m)^{\otimes p}(Z)
 e^{\eta R_{t_m,s}(Z)}\dd Z\right)^{N/p}
 \right]\\
 &\quad=\frac1{\eta p}\log
 \int\omega(t_m)^{\otimes p}(Z)
 e^{\eta R_{t_m,s}(Z)}\dd Z.
\end{aligned}
\]
Using the inequalities $\log v\le v-1$ for $v>0$ and
$e^v-1\le v+\frac12v^2e^{|v|}$ for $v\in\R$, we obtain
\[
\begin{aligned}
 &\frac1{\eta p}\log
 \int\omega(t_m)^{\otimes p}(Z)
 e^{\eta R_{t_m,s}(Z)}\dd Z\\
 &\quad\le\frac1{\eta p}
 \int\omega(t_m)^{\otimes p}(Z)
 \big(e^{\eta R_{t_m,s}(Z)}-1\big)\dd Z\\
 &\quad\le\frac1p
 \int\omega(t_m)^{\otimes p}(Z)R_{t_m,s}(Z)\dd Z\\
 &\qquad+\frac{\eta}{2p}
 \int\omega(t_m)^{\otimes p}(Z)
 |R_{t_m,s}(Z)|^2e^{\eta|R_{t_m,s}(Z)|}\dd Z.
\end{aligned}
\]
Substituting this estimate into \eqref{eq:gibbs}
yields \eqref{eq:factor}.
\end{proof}
To bound the last two terms in \eqref{eq:factor},
we first estimate the first moment of $R_{t_m,s}$
while preserving the sign of the integrand.
\begin{lemma}\label{lem:linear}
For $0\le s\le t-t_m$, the first moment of the batch error satisfies
\begin{equation}\label{eq:linear}
 \left|\int \omega(t_m)^{\otimes p}(Z)R_{t_m,s}(Z)\dd Z\right|\le Cs .
\end{equation}
\end{lemma}
To control the quadratic remainder in \eqref{eq:factor},
we estimate the weighted second moment of $R_{t_m,s}$.

\begin{lemma}\label{lem:secondmoment}
For $0<\eta\le\eta_0$ and $0\le s\le t-t_m$,
\begin{equation}\label{eq:secondmoment}
 \int \omega(t_m)^{\otimes p}(Z)|R_{t_m,s}(Z)|^2 e^{\eta|R_{t_m,s}(Z)|}\dd Z\le Cs .
\end{equation}
\end{lemma}

We prove Lemmas~\ref{lem:linear} and~\ref{lem:secondmoment} in Sections~\ref{sec:linear} and~\ref{sec:quadratic}, respectively. Substituting both bounds into \eqref{eq:factor} gives the main estimate of this section. Since the bound holds for every fixed partition, it also controls the average in the second time integral of \eqref{eq:terms}.

\begin{proposition}\label{prop:second}
For every $t\in[t_m,\min\{t_{m+1},T\}]$, every partition $\boldsymbol{\xi}$ and $0\le s\le t-t_m$,
\begin{equation}\label{eq:second}
 \frac1{Np}\int\widetilde F^{N,\boldsymbol{\Xi}}(t_m,X^N)\sum_{i=1}^N R_{t_m,s}(X_{\xi(i)})\dd X^N
 \le C\cH_N\big(\widetilde F^{N,\boldsymbol{\Xi}}(t_m)\mid\omega(t_m)^{\otimes N}\big)+Cs .
\end{equation}
\end{proposition}

\begin{proof}
Fix $0<\eta\le\eta_0$ as in Proposition~\ref{prop:reduction}. By Lemmas~\ref{lem:linear} and~\ref{lem:secondmoment}, the sum of the last two terms in \eqref{eq:factor} is bounded above by
\[
 \frac{Cs}{p}+\frac{\eta Cs}{2p}\le Cs .
\]
Since $\eta$ is independent of $N$, $t_m$, $s$ and $\boldsymbol{\xi}$, this proves \eqref{eq:second}.
\end{proof}
\subsection{Estimate of the first moment}\label{sec:linear}
To prove Lemma~\ref{lem:linear}, 
we keep the sign of $R_{t_m,s}$ when integrating over the initial positions.
A direct estimate of $|R_{t_m,s}|$ by comparing $Y$ and $U$ would
lose a logarithmic factor. Indeed, for $0<s<1$, consider a batch
whose minimum initial separation $d$ lies between $\sqrt{s}$ and
$1$. In the estimate of Lemma~\ref{lem:motion}, the displacement
of the coupled particles contributes a factor $s/d$ and the
gradient bound \eqref{eq:gradW} contributes a further factor $1/d$.
Integrating the resulting bound in the relative position of a
closest pair in two dimensions leads to the radial integral
\[
 \int_{\sqrt{s}}^1 \frac{s}{r^2}\,r\dd r
 =\frac{s}{2}|\log s|.
\]
We avoid this loss by comparing the joint densities of the two
systems at $t_m+s$. The relative entropy of a single batch then
allows us to estimate the first moment without differentiating
$W_{t_m+s}$.

\begin{proof}[Proof of Lemma~\ref{lem:linear}]
By the definition of $R_{t_m,s}$ in \eqref{eq:R}, we have
\[
\begin{aligned}
 &\int\omega(t_m)^{\otimes p}(Z)R_{t_m,s}(Z)\dd Z\\
 &\quad=-\frac{2}{p-1}\sum_{1\le a<b\le p}\bigg[
 \int\omega(t_m)^{\otimes p}(Z)
 \E\big[W_{t_m+s}(Y_a(s;Z),Y_b(s;Z))\big]\dd Z\\
 &\hspace{30mm}
 {}-\int\omega(t_m)^{\otimes p}(Z)
 \E\big[W_{t_m+s}(U_a(s;z_a),U_b(s;z_b))\big]\dd Z
 \bigg].
\end{aligned}
\]
To compare the two integrals, we consider the joint densities
generated by the batch dynamics and the McKean--Vlasov
dynamics starting from the same product density
$\omega(t_m)^{\otimes p}$. By Corollary~\ref{cor:rbm-density}
with $N=p$ and initial time $t_m$, the particles in \eqref{eq:Y}
have a bounded joint density at $t_m+s$, which we denote by
$\rho(t_m+s)$. On the other hand, the
independent reference particles in \eqref{eq:U} have joint
density $\omega(t_m+s)^{\otimes p}$ at time $t_m+s$, as in
the proof of Lemma~\ref{lem:transported}. Consequently,
\begin{equation}\label{eq:duality}
\begin{aligned}
 &\int\omega(t_m)^{\otimes p}(Z)R_{t_m,s}(Z)\dd Z\\
 &\quad=-\frac{2}{p-1}\sum_{1\le a<b\le p}
 \int W_{t_m+s}(z_a,z_b)
 \big[\rho(t_m+s,Z)-\omega(t_m+s)^{\otimes p}(Z)\big]\dd Z.
\end{aligned}
\end{equation}
By the cancellation in \eqref{eq:center}, the right hand side of
\eqref{eq:duality} is the drift contribution to the evolution of
the unnormalized relative entropy of this batch. We therefore set
\[
 H(s)=p\,\cH_p\big(\rho(t_m+s)\mid\omega(t_m+s)^{\otimes p}\big).
\]
Since the two initial densities coincide, $H(0)=0$.
By Lemma~\ref{lem:vorticity}, $\omega(t_m)$ satisfies the bounds
in Assumption~\ref{ass:initial} uniformly in $t_m$. We can thus
apply \eqref{eq:conditional} on $[t_m,t_m+s]$ with initial density
$\omega(t_m)^{\otimes p}$ and $N=p$, so that all particles belong
to one batch. Multiplying by $p$, we obtain
\begin{equation}\label{eq:mean}
\begin{aligned}
 0\le H(s)
 &\le -\frac{2}{p-1}\int_0^s\int \rho(t_m+r,Z)
       \sum_{1\le a<b\le p}W_{t_m+r}(z_a,z_b)\dd Z\dd r\\
 &=-\frac{2}{p-1}\int_0^s\sum_{a<b}\int W_{t_m+r}(z_a,z_b)
       \big[\rho(t_m+r,Z)-\omega(t_m+r)^{\otimes p}(Z)\big]\dd Z\dd r\\
 &=\int_0^s\int\omega(t_m)^{\otimes p}(Z)R_{t_m,r}(Z)\dd Z\dd r .
\end{aligned}
\end{equation}
Here, the first equality is due to the cancellation \eqref{eq:center}:
\[
 \int W_{t_m+r}(z_a,z_b)\,\omega(t_m+r)^{\otimes p}(Z)\dd Z=0
 \qquad\text{for every }a<b.
\]
This identity allows us to subtract the product density in
the second line of \eqref{eq:mean}. The last equality follows
from \eqref{eq:duality} with $s$ replaced by $r$.

We next bound the first moment in terms of $H(s)$. Since
$W_{t_m+s}$ can grow quadratically at infinity, we first use
\eqref{eq:moment} and the Gaussian upper bound in \eqref{eq:reg}
to obtain
\[
\begin{aligned}
 \int (1+|Z|^2)^2\rho(t_m+s,Z)\dd Z
 &=\int\omega(t_m)^{\otimes p}(Z)
       \E\big[(1+|Y(s;Z)|^2)^2\big]\dd Z\\
 &\le C\int\omega(t_m)^{\otimes p}(Z)(1+|Z|^2)^2\dd Z
 \le C .
\end{aligned}
\]
The same fourth moment bound holds for
$\omega(t_m+s)^{\otimes p}$ by \eqref{eq:reg}.
Note that for any two probability densities $f$ and $g$,
\[
 f-g=(\sqrt{f}-\sqrt{g})(\sqrt{f}+\sqrt{g}),
 \qquad (\sqrt{f}+\sqrt{g})^2\le 2(f+g).
\]
Using these relations with $f=\rho(t_m+s)$ and
$g=\omega(t_m+s)^{\otimes p}$ and applying the Cauchy--Schwarz
inequality, we obtain
\[
\begin{aligned}
 &\left|\int W_{t_m+s}(z_a,z_b)
  \big[\rho(t_m+s,Z)-\omega(t_m+s)^{\otimes p}(Z)\big]\dd Z\right|^2\\
 &\quad\le 2\int |W_{t_m+s}(z_a,z_b)|^2
       \big[\rho(t_m+s,Z)+\omega(t_m+s)^{\otimes p}(Z)\big]\dd Z\\
 &\qquad\quad{}\times\int
 \left(\sqrt{\rho(t_m+s,Z)}
       -\sqrt{\omega(t_m+s)^{\otimes p}(Z)}\right)^2\dd Z
\\
 &\quad\le C H(s).
\end{aligned}
\]
Here the growth bound in \eqref{eq:center} and the fourth moment
estimates control the first integral. For the second integral, one can use the classical inequality
between the Hellinger distance and the relative entropy,
\[
 \int\left(
 \sqrt{\rho(t_m+s,Z)}
 -\sqrt{\omega(t_m+s)^{\otimes p}(Z)}
 \right)^2\dd Z
 \le H(s),
\]
which follows directly from the elementary inequality
$(\sqrt{v}-1)^2\le v\log v-v+1$ for $v\ge0$.
Taking square roots and summing over the pairs in \eqref{eq:duality} gives
\begin{equation}\label{eq:first-moment-entropy}
 \left|\int\omega(t_m)^{\otimes p}(Z)R_{t_m,s}(Z)\dd Z\right|
 \le C\sqrt{H(s)} .
\end{equation}

Combining \eqref{eq:mean} and \eqref{eq:first-moment-entropy},
we obtain
\[
 H(s)\le C\int_0^s\sqrt{H(r)}\dd r .
\]
By \eqref{eq:mean}, \eqref{eq:crude} and \eqref{eq:reg},
$H(r)\le Cr$ on this interval, so its supremum is finite.
Applying the integral inequality at each time in $[0,s]$ yields
\[
 \sup_{0\le r\le s}H(r)
 \le Cs\left(\sup_{0\le r\le s}H(r)\right)^{1/2}.
\]
It follows that $H(s)\le Cs^2$. Substituting this bound into
\eqref{eq:first-moment-entropy} proves \eqref{eq:linear}.
\end{proof}
\subsection{Estimate of the weighted second moment}\label{sec:quadratic}
To prove Lemma~\ref{lem:secondmoment}, we use \eqref{eq:absorb} to control the exponential weight by the Gaussian decay of the reference density. It remains to estimate $|R_{t_m,s}(Z)|^2$ for a given configuration $Z$. We use the same Brownian increments in \eqref{eq:Y} and \eqref{eq:U} so that the noise cancels in the difference $Y_a(s;Z)-U_a(s;z_a)$.

The size of this difference depends on the initial separation of the particles. For distinct starting positions, set
\[
 d(Z)=1\wedge\min_{1\le a<b\le p}|z_a-z_b|.
\]
Near collisions we use \eqref{eq:crude}, which is uniform in $d(Z)$. For larger separations, we estimate $Y_a-U_a$ and apply \eqref{eq:gradW} to obtain the factor $s/d(Z)^2$.

\begin{lemma}\label{lem:motion}
For $Z=(z_1,\ldots,z_p)$ with distinct entries and $0\le s\le t-t_m$,
\begin{equation}\label{eq:motion}
 |R_{t_m,s}(Z)|\le C(1+|Z|^2)
       \min\left\{1,\frac{s}{d(Z)^2}\right\}.
\end{equation}
\end{lemma}
\begin{proof}
Write $d=d(Z)$. The growth estimate \eqref{eq:crude} gives
\[
 |R_{t_m,s}(Z)|\le C(1+|Z|^2)
\]
uniformly in the initial separation. To see how the synchronous
coupling improves this bound for small $s$, suppose for the moment
that every particle in both systems stays within a distance $d/4$
of its initial position throughout $[0,s]$.

Under this assumption, any two particles in the same system remain
at least $d/2$ apart. By \eqref{eq:kernel}, the batch drift is
then bounded by $C/d$. The same bound holds for the reference drift
by \eqref{eq:velocity} and $d\le1$. Since $Y_a$ and $U_a$ start
at $z_a$ and are driven by the same Brownian motion, the Brownian
increments cancel when we subtract \eqref{eq:U} from \eqref{eq:Y}.
Thus, for $1\le a\le p$,
\begin{equation}\label{eq:displacement}
\begin{aligned}
 |Y_a(s;Z)-U_a(s;z_a)|
 &\le \frac1{p-1}\sum_{b\ne a}\int_0^s
     |K(Y_a(r;Z)-Y_b(r;Z))|\dd r\\
 &\quad+\int_0^s |(K*\omega)(t_m+r,U_a(r;z_a))|\dd r
 \le \frac{Cs}{d}.
\end{aligned}
\end{equation}
Each point on the segment joining $Y_a(s;Z)$ and $U_a(s;z_a)$
also lies within $d/4$ of $z_a$. Hence, as we interpolate between
the two configurations, each pair remains at least $d/2$ apart.
For $1\le a<b\le p$, the mean value theorem and \eqref{eq:gradW}
therefore give
\[
\begin{aligned}
 &\big|W_{t_m+s}(Y_a(s;Z),Y_b(s;Z))
       -W_{t_m+s}(U_a(s;z_a),U_b(s;z_b))\big|\\
 &\quad\le \frac{C(1+|Z|^2)}{d}
 \big(|Y_a(s;Z)-U_a(s;z_a)|+|Y_b(s;Z)-U_b(s;z_b)|\big)\\
 &\quad\le C(1+|Z|^2)\frac{s}{d^2},
\end{aligned}
\]
where the last inequality follows from \eqref{eq:displacement}.
Together with \eqref{eq:crude}, this calculation suggests the bound
\[
 |R_{t_m,s}(Z)|\le C(1+|Z|^2)
 \min\left\{1,\frac{s}{d^2}\right\}.
\]

The difficulty is that $d$ controls only the initial separation.
Although the Brownian increments cancel in $Y_a-U_a$, different
particles in the same batch are driven by independent Brownian
motions and may come arbitrarily close during $[0,s]$.
We now verify the displacement condition used above when the
Brownian increments are small and estimate the contribution of
the remaining paths.

Fix a sufficiently small constant $c_0\in(0,1]$. If $s\ge c_0d^2$,
then $\min\{1,s/d^2\}\ge c_0$, so \eqref{eq:motion} follows
directly from \eqref{eq:crude}. For $s<c_0d^2$, consider the event
\[
 E_s=\left\{\max_{1\le a\le p}\sup_{0\le r\le s}
             \sqrt{2\nu}|B_r^a|\le \frac d{16}\right\}.
\]
Let $\sigma$ be the first time a particle in either system moves
a distance $d/4$ from its initial position. Up to $\sigma$, both
drifts are bounded by $C/d$ as above. Thus, on $E_s$, for every
$0\le r\le s$ and $1\le a\le p$,
\[
\begin{aligned}
 &\max\big\{|Y_a(r\wedge\sigma;Z)-z_a|,
             |U_a(r\wedge\sigma;z_a)-z_a|\big\}\\
 &\qquad\le \frac d{16}+\frac{Cs}{d}
 \le \left(\frac1{16}+Cc_0\right)d\le\frac d8,
\end{aligned}
\]
provided we choose $c_0$ so that $Cc_0\le1/16$. If $\sigma\le s$,
continuity would give a displacement of $d/4$ at $\sigma$,
contradicting this bound. Hence $\sigma>s$ on $E_s$, and the
preceding estimate for the difference of the two values of
$W_{t_m+s}$ holds throughout this event.

On $E_s^c$, we use the fourth moment of the Brownian increments.
By Markov's inequality and Doob's maximal inequality,
\[
 \mathbb P(E_s^c)
 \le \frac{C}{d^4}\sum_{a=1}^p
       \E\left[\sup_{0\le r\le s}|B_r^a|^4\right]
 \le \frac{C}{d^4}\sum_{a=1}^p\E|B_s^a|^4
 \le C\frac{s^2}{d^4}.
\]
By \eqref{eq:center}, \eqref{eq:moment} and the boundedness of
the drift in \eqref{eq:U}, the second moments of both values of
$W_{t_m+s}$ are bounded by $C(1+|Z|^2)^2$. The Cauchy--Schwarz
inequality therefore yields
\[
\begin{aligned}
 &\E\Big[\mathbf 1_{E_s^c}
   \big|W_{t_m+s}(Y_a(s;Z),Y_b(s;Z))
       -W_{t_m+s}(U_a(s;z_a),U_b(s;z_b))\big|\Big]\\
 &\qquad\le C(1+|Z|^2)\mathbb P(E_s^c)^{1/2}
 \le C(1+|Z|^2)\frac{s}{d^2}.
\end{aligned}
\]
Combining the contributions from $E_s$ and $E_s^c$ and summing
over all pairs in \eqref{eq:R} proves \eqref{eq:motion}.
\end{proof}

\begin{proof}[Proof of Lemma~\ref{lem:secondmoment}]
Combining \eqref{eq:absorb} and \eqref{eq:motion} and absorbing $(1+|Z|^2)^2$ into the Gaussian, we obtain
\[
\begin{aligned}
 \int\omega(t_m)^{\otimes p}(Z)|R_{t_m,s}(Z)|^2 e^{\eta|R_{t_m,s}(Z)|}\dd Z
 \le C\int e^{-a_T|Z|^2/4}\min\left\{1,\frac{s^2}{d(Z)^4}\right\}\dd Z .
\end{aligned}
\]
The left hand side vanishes at $s=0$, and for $s\ge1$ the Gaussian integral gives the desired bound. For $0<s<1$, the definition of $d(Z)$ gives
\[
 \min\left\{1,\frac{s^2}{d(Z)^4}\right\}
 \le s^2+\sum_{1\le a<b\le p}\mathbf 1_{\{|z_a-z_b|<1\}}
                 \min\left\{1,\frac{s^2}{|z_a-z_b|^4}\right\}.
\]
The first term contributes at most $Cs^2$. For each pair, integrating in the other $p-2$ positions and in the midpoint $(z_a+z_b)/2$ leaves an integral in the relative position $z_a-z_b$. In polar coordinates with $r=|z_a-z_b|$, the two bounds in the minimum coincide at $r=\sqrt{s}$. Up to a constant, the integral is bounded by
\begin{equation}\label{eq:radial}
 \int_0^{\sqrt{s}}r\dd r+
        s^2\int_{\sqrt{s}}^1 r^{-3}\dd r
 =\frac{s}{2}+\frac{s-s^2}{2}\le s .
\end{equation}
Summing over the $p(p-1)/2$ pairs proves \eqref{eq:secondmoment}.
\end{proof}

\section{Proof of the main results}\label{sec:conclusion}

In this section, we combine the estimates for the reference
interaction term and the batch correction term on each refresh
interval. We then average over the partition history and iterate
the resulting inequality up to any $t\in[0,T]$.

\begin{proof}[Proof of Theorem~\ref{thm:main}]
Corollary~\ref{cor:rbm-density} gives global existence and uniqueness
of the strong solution and rules out collisions within each batch.
It remains to prove \eqref{eq:history}. Let
$t_m<t\le\min\{t_{m+1},T\}$ and fix the partitions drawn before
$t_m$. Since the density at $t_m$ is independent of
$\boldsymbol{\xi}_m$, we can average \eqref{eq:terms} over
$\boldsymbol{\xi}_m$ and apply Proposition~\ref{prop:first}
to the reference interaction term. Proposition~\ref{prop:second}
bounds the batch correction term for every partition, so the
same bound holds after averaging. Integrating in $s$ over
$[0,t-t_m]$ gives
\begin{equation}\label{eq:conditional-step}
\begin{aligned}
 &\E_{\boldsymbol{\xi}_m}
 \left[\cH_N\big(\widetilde F^{N,\boldsymbol{\Xi}}(t)
                 \mid\omega(t)^{\otimes N}\big)\right]\\
 &\quad\le \big(1+C(t-t_m)\big)
 \cH_N\big(\widetilde F^{N,\boldsymbol{\Xi}}(t_m)
           \mid\omega(t_m)^{\otimes N}\big)
 +C\frac{t-t_m}{N}+C(t-t_m)^2 .
\end{aligned}
\end{equation}
The constant is independent of the earlier partitions.
Averaging over these partitions yields
\begin{equation}\label{eq:step}
\begin{aligned}
 &\E_{\boldsymbol{\Xi}}\cH_N
 \big(\widetilde F^{N,\boldsymbol{\Xi}}(t)
      \mid\omega(t)^{\otimes N}\big)\\
 &\quad\le \big(1+C(t-t_m)\big)
 \E_{\boldsymbol{\Xi}}\cH_N
 \big(\widetilde F^{N,\boldsymbol{\Xi}}(t_m)
          \mid\omega(t_m)^{\otimes N}\big)
 +C\frac{t-t_m}{N}+C(t-t_m)^2 .
\end{aligned}
\end{equation}

Multiplying \eqref{eq:step} by $e^{-Ct}$ and using
$1+C(t-t_m)\le e^{C(t-t_m)}$, we find
\[
\begin{aligned}
 &e^{-Ct}\E_{\boldsymbol{\Xi}}\cH_N
 \big(\widetilde F^{N,\boldsymbol{\Xi}}(t)
      \mid\omega(t)^{\otimes N}\big)\\
 &\quad-e^{-Ct_m}\E_{\boldsymbol{\Xi}}\cH_N
 \big(\widetilde F^{N,\boldsymbol{\Xi}}(t_m)
      \mid\omega(t_m)^{\otimes N}\big)
 \le C\left(\frac{t-t_m}{N}+(t-t_m)^2\right).
\end{aligned}
\]
We sum over the $m$ complete intervals preceding $t_m$ and the
interval $[t_m,t]$. The intermediate terms cancel since the
particle positions are continuous at each refresh time. The initial
relative entropy vanishes because the initial law is
$\omega_0^{\otimes N}$ for every partition history. Using
$m\tau=t_m$ and $0<t-t_m\le\tau$, we obtain
\[
\begin{aligned}
 &e^{-Ct}\E_{\boldsymbol{\Xi}}\cH_N
 \big(\widetilde F^{N,\boldsymbol{\Xi}}(t)
      \mid\omega(t)^{\otimes N}\big)\\
 &\qquad\le C\left[m\left(\frac{\tau}{N}+\tau^2\right)
                   +\frac{t-t_m}{N}+(t-t_m)^2\right]
 \le Ct\left(\frac1N+\tau\right).
\end{aligned}
\]
Multiplying by $e^{Ct}$ and taking the supremum over $[0,T]$
proves \eqref{eq:history}.
\end{proof}

We now deduce the relative entropy and marginal estimates for
the law averaged over the partition history.

\begin{proof}[Proof of Corollary~\ref{cor:averaged}]
Since $\widetilde F^N(t)=
\E_{\boldsymbol{\Xi}}\widetilde F^{N,\boldsymbol{\Xi}}(t)$,
convexity of relative entropy and Theorem~\ref{thm:main} give
\[
 \cH_N\big(\widetilde F^N(t)\mid\omega(t)^{\otimes N}\big)
 \le \E_{\boldsymbol{\Xi}}\cH_N
 \big(\widetilde F^{N,\boldsymbol{\Xi}}(t)
      \mid\omega(t)^{\otimes N}\big)
 \le C_T\left(\frac1N+\tau\right).
\]
\end{proof}

\begin{proof}[Proof of Corollary~\ref{cor:chaos}]
Relabeling the particles preserves the joint law of the initial
positions, the Brownian motions and the uniform random partitions.
Hence the averaged density $\widetilde F^N(t)$ is symmetric.
For $1\le k\le N$, divide the labels into $\lfloor N/k\rfloor$
disjoint groups of size $k$ and a possible remainder. By the chain rule, the unnormalized relative entropy is at
least the sum of the relative entropies of the group marginals
with respect to their product reference laws. Dropping the
nonnegative contribution of the remaining particles and using
symmetry, we obtain
\[
 \left\lfloor\frac Nk\right\rfloor k\,
 \cH_k\big(\widetilde F_k^N(t)\mid\omega(t)^{\otimes k}\big)
 \le N\cH_N\big(\widetilde F^N(t)\mid\omega(t)^{\otimes N}\big).
\]
The Csisz\'ar--Kullback--Pinsker inequality and
$\lfloor N/k\rfloor\ge N/(2k)$ then give
\[
\begin{aligned}
 \|\widetilde F_k^N(t)-\omega(t)^{\otimes k}\|_{L^1((\R^2)^k)}^2
 &\le 2k\,\cH_k\big(\widetilde F_k^N(t)\mid\omega(t)^{\otimes k}\big)\\
 &\le 4k\,\cH_N\big(\widetilde F^N(t)\mid\omega(t)^{\otimes N}\big).
\end{aligned}
\]
Corollary~\ref{cor:averaged} now yields \eqref{eq:marginal}.
\end{proof}

\section*{Acknowledgments}
Zhenyu Huang would like to thank Prof. Pierre-Emmanuel Jabin for helpful discussions, and Prof. Zhenfu Wang for his hospitality during a visit in May~2026 and for pointing out that constructing the symmetric function $W$ in \eqref{eq:W} is key to controlling the singularity of the Biot--Savart kernel. Shi Jin acknowledges the support of NSFC grants No.~12531016 and No.~92270001. The authors also acknowledge the support of the Fundamental Research Funds for the Central Universities. 

\section*{Disclosure on AI Use}
We began studying the mean field error of the RBM for singular interactions in 2024. Our earlier work treated Lipschitz interaction kernels in \cite{HuangJinLi2025} and vortex blob dynamics in \cite{Huang2026}. In developing the proof for the Biot--Savart
kernel, GPT~6.3~Astra suggested introducing the batch flow
$Y$ and using the duality formula \eqref{eq:pullback} to
express the integrals at time $t_m+s$ in terms of the particle positions at $t_m$. This representation allows us to exploit the independence of the new partition from the particle positions at the beginning of each refresh interval.
GPT~6.3~Astra also provided a rigorous proof of the weighted
second moment estimate in Lemma~\ref{lem:secondmoment}. We also used GPT~6.3~Astra to help check the proofs and polish
the language of the manuscript. We fully understand all
AI-generated content included in this work and take full
responsibility for the contents of this manuscript.
\raggedbottom
\interlinepenalty=10000
\linespread{0.96}
\bibliographystyle{siamplain}
\bibliography{vortices}
\end{document}